\documentclass[a4paper]{amsart}
\usepackage[utf8]{inputenc}
\usepackage[T1]{fontenc}
\usepackage{amsmath,amssymb,amsthm}
\usepackage{enumitem}
\usepackage[%pagebackref,
colorlinks=true, linkcolor=blue, citecolor=blue]{hyperref}

\numberwithin{equation}{section}

\newtheorem{theorem}{Theorem}[section]
\newtheorem{lemma}[theorem]{Lemma}

\newtheorem{question}[theorem]{Question}
\newtheorem{proposition}[theorem]{Proposition}
\newtheorem{corollary}[theorem]{Corollary}

\theoremstyle{definition}
\newtheorem{definition}[theorem]{Definition}
\newtheorem{example}[theorem]{Example}
\newtheorem{notation}[theorem]{Notation}

\theoremstyle{remark}
\newtheorem{remark}[theorem]{Remark}

\newcommand{\K}{\mathbb{K}}
\newcommand{\Z}{\mathbb{Z}}
\newcommand{\gl}{\mathfrak{gl}}
\renewcommand{\sl}{\mathfrak{sl}}
\newcommand{\odo}{\odot}
\newcommand{\bv}[1]{\overline{#1}}
\newcommand{\NR}{\mathrm{NR}}
\newcommand{\Coder}{\mathrm{Coder}}
\newcommand{\Ge}{\mathrm{G}}
\newcommand{\mult}{\mathrm{mult}}
\newcommand{\sgn}{\mathrm{sgn}}
\renewcommand{\bar}{\overline}

\newcommand{\Id}{\operatorname{Id}}
\newcommand{\Hom}{\operatorname{Hom}}

\newcommand{\REnd}{\operatorname{REnd}}

\newcommand{\Tr}{\operatorname{Tr}}

\newcommand{\Span}{\operatorname{Span}}
\newcommand{\Def}{\operatorname{Def}}

\newcommand{\sF}{\mathcal{F}}

\newcommand{\sI}{\mathcal{I}}

\begin{document}

\setlist{itemsep=5pt}
\setlist[enumerate]{itemsep=5pt}

\title{Lie formality of matrix algebras detects associative formality}
\author{Marco Manetti}
\address{Dipartimento di Matematica Guido Castelnuovo, Sapienza Universit\`a di Roma, 00185 Roma, Italy.}
\email{manetti@mat.uniroma1.it}

\begin{abstract}
We prove that a differential graded associative algebra $A$ over a field of characteristic $0$ is associatively formal if and only if the differential graded Lie algebra of $n\times n$ matrices with coefficients in $A$ is DG-Lie formal for infinitely many values of $n$. We deduce that, for a coherent sheaf $\sF$ on an algebraic scheme over a field of characteristic 0, the algebra of derived endomorphisms $\REnd(\sF)$ is associatively formal if and only if 
$\REnd(\sF^{\oplus n})$ is DG-Lie formal for infinitely many values of $n$. Together the main result of \cite{BMM2}, this gives a proof of the associative formality of $\REnd(\sF)$ for every polystable coherent sheaf $\sF$ on a smooth complex projective surface of Kodaira dimension $0$. 
\end{abstract}


\maketitle

\section{Introduction}

The aim of this paper is to compare formality  in the category $\mathbf{DGA}$ of 
non-unital differential graded associative algebras,  with formality in the category $\mathbf{DGL}$ of differential graded Lie algebras, both defined over the same field of characteristic $0$.  

Let $\mathbf{C}$ be one of the above categories; one of its objects $A$  is called \emph{formal in $\mathbf{C}$} if there exists a zig-zag of  quasi-isomorphisms in $\mathbf{C}$ connecting $A$ with its cohomology algebra $H^*(A)$:
\[A\xleftarrow\sim
B_1\xrightarrow\sim \cdots \xleftarrow\sim
B_n\xrightarrow\sim H^*(A).\] 
In the rest of this paper we shall call  \emph{associative formality} the formality in $\mathbf{DGA}$ and  \emph{DG-Lie formality} the formality in $\mathbf{DGL}$. The Lie-ification functor 
$\mathbf{DGA}\to \mathbf{DGL}$, obtained by replacing the associative product with its graded commutator, preserves quasi-isomorphisms and cohomology. Thus, given  a differential graded associative algebra $A$, we have that if $A$ is  associatively formal then it is also DG-Lie formal. The converse is generally false: for instance, every commutative differential graded algebra is  DG-Lie formal.

Before stating the main result of this paper, let us fix some notation and terminology. All the algebras are considered over a fixed field $\K$ of characteristic $0$. 
By a DG-algebra we mean a differential graded associative $\K$-algebra, possibly without unit. 
Given a DG-algebra $A$, for every positive integer $n$ we denote by 
$M_n(A)$ (resp.: $\gl_n(A)$) the DG-algebra (resp.: DG-Lie algebra)  of $n\times n$ matrices with coefficients in $A$; the DG-Lie algebra  $\gl_n(A)$ is the Lie-ification  of the DG-algebra $M_n(A)\cong A\otimes M_n(\K)$.

\begin{theorem}[see Corollary~\ref{cor.mainth}]\label{thm.main2}
A DG-algebra $A$ is associatively formal  if and only if  
$\gl_n(A)$ is DG-Lie formal   for infinitely many values of  $n$.
\end{theorem}

One implication of the above theorem is trivial. In fact, 
since the differential acts separately on matrix coefficients we have a functorial isomorphism of graded associative algebras
$H^*(M_n(A))\cong M_n(H^*(A))$. Therefore, 
if $A$ is quasi-isomorphic to $B$, then  
$M_n(A)$ is quasi-isomorphic to $M_n(B)$ for every $n$. In particular, if $A$ is associatively formal,  then $M_n(A)$ is associatively formal  for every $n>0$. A fortiori, 
$\gl_n(A)$ is also DG-Lie formal for every $n$. 

We shall  see in Remark~\ref{rem.AL} that it is necessary to consider infinitely many values of $n$: more precisely, for every positive integer $n$ there exists  a non-formal DG-algebra $A$ such that 
$\gl_m(A)$ is DG-Lie formal for every $m\le n$.

Theorem~\ref{thm.main2} applies in particular to the algebras of endomorphisms of an object 
in a pre-triangulated DG-category. Using a DG-enhancement of
the bounded derived category of coherent sheaves (see e.g.\cite{CS} and references therein) we get, as a particular case, the
following corollary.

\begin{corollary}\label{cor.main2} 
Let $\sF$ be a coherent sheaf on an algebraic scheme over a field of characteristic $0$. Then the DG-algebra $\REnd(\sF)$ of derived endomorphisms of $\sF$ is associatively formal if and only if the DG-Lie algebra $\gl_n(\REnd(\sF))$, i.e., the Lie-ification of 
$\REnd(\sF^{\oplus n})$, is formal for infinitely many values of $n$.
\end{corollary}  

In Subsection~\ref{subsec.coherent} we shall also see how Corollary~\ref{cor.main2}
complements, and in some sense completes, the DG-Lie formality criteria of  \cite{BMM2,BMM1}.

\medskip\noindent
\textbf{Structure of the paper.} We constantly use the well known fact that a DG-algebra (resp.: DG-Lie algebra) is associatively formal (resp.: DG-Lie formal) if and only if it is gauge $m$-formal as $A_{\infty}$-algebra (resp.: $L_{\infty}$-algebra) for every $m>0$, see e.g. \cite{Emp26,kaledin,lunts}. For  simplicity we work with $A_{\infty}[1]$-algebras, that are  $A_{\infty}$-algebras with degrees shifted by $1$. In Section~\ref{sec.extension} we recollect some facts about base change and symmetrization of $A_{\infty}[1]$-algebras. 
Then we prove a Loday--Quillen--Tsygan type comparison between Hochschild cochains of $A$ and Chevalley--Eilenberg cochains of $\gl_n(A)$
in the range of arities $p\le n$ (Theorem~3.8), and we prove that gauge $m$-formality of  $\gl_{m+2}(A)$ implies the gauge $m$-formality of $A$. 
The last section contains the analogous result for commutative formality, the equivalence between associative formality of $A$ and DG-Lie formality of $\gl(A)=\lim_n\gl_n(A)$, a formality criterion for cyclic DG-algebras of degree 2, and a brief discussion about formality of derived endomorphisms of coherent sheaves.

\medskip\noindent
\textbf{AI disclosure.} During the preparation of the paper the author benefited from some interactions with Claude Opus 5.5, which initially worked on some material written during the preparation of the articles \cite{indam,Ma15}, and containing Theorem~\ref{thm.main2} in conjectural form together with some ideas of proof and supporting evidence. In particular, AI tools have been essential in the proof of a particular case of Theorem~\ref{thm.LQT}, then extended in its actual form and polished by the author. In the final stage of writing, AI tools have been used for double checking, grammar correction and typos detection.  The paper is entirely written by the author, who verified all arguments and references, and takes full responsibility for the content.

\bigskip
\section{Associative extension and symmetrization of \texorpdfstring{$A_{\infty}[1]$}{A-infinity[1]}-algebras}
\label{sec.extension}

\begin{notation}
We always work over a fixed field $\K$ of characteristic $0$. For every positive integer $n$ we denote  by $M_n$  the associative algebra of $n\times n$
matrices with coefficients in $\K$, and by $\gl_n(\K)$ the Lie algebra $(M_n,[-,-])$, i.e. the same vector space endowed with the commutator bracket.
\end{notation}

The material of this section is standard, although difficult to find in the literature; it is written for the reader's convenience and for fixing notation.

Following \cite[Ch. 11]{LMDT},  for a graded vector space $V$ we denote by:

\begin{enumerate}[leftmargin=1em, itemindent=1em]
\item $\bar{v}$ the degree of a homogeneous vector $v\in V$;

\item $T^c(V)=\bigoplus_{n>0}V^{\otimes n}$ the reduced tensor coalgebra generated by
$V$, and  by $\pi\colon T^c(V)\to V$ the projection on the first direct summand;

\item $\Ge(V)=\Hom^*(T^c(V),V)=\prod_{h=1}^\infty \Ge_h(V)$, where  $\Ge_h(V)=\Hom^*(V^{\otimes h},V)$.
\end{enumerate}

A fundamental  property of reduced tensor coalgebras is that morphisms and coderivations are uniquely determined by their left composition with $\pi$ in the way described below. 

For every pair of graded vector spaces $U,V$ and every map $f\in \Hom^0(T^c(U),V)$, there exists a unique morphism of graded coalgebras $f_{\otimes}\colon T^c(U)\to T^c(V)$ such that
$\pi f_{\otimes}=f$. We call $f_{\otimes}$ the multiplicative extension of $f$, and its explicit formula is

\begin{equation}\label{equ.Tmulti}
f_{\otimes}(u_{1}\otimes\cdots\otimes u_{n})=\sum_{s=1}^{n}\sum_{\, 1\le
i_{1}<i_{2}<\cdots<i_{s}=n}\!\!\!\!f(u_{1}\otimes\cdots\otimes
u_{i_{1}})\otimes
\cdots\otimes f(u_{i_{s-1}+1}\otimes\cdots\otimes u_{i_{s}}),\end{equation}
for every $u_1,\ldots,u_n\in U$; in particular, $f_{\otimes}(U^{\otimes n})\subset \bigoplus_{i=1}^n
V^{\otimes i}$.  Writing $f=\sum_{i\ge 1}f_i$, with $f_i\colon U^{\otimes i}\to V$ for every $i$, 
since $\pi f_{\otimes}=f$ it follows that 
$f_1$ is exactly the restriction of $f_{\otimes}$ to $U^{\otimes 1}$.

For every homogeneous map $\alpha\in \Ge(V)=\Hom^*(T^c(V),V)$ of degree $k$, there exists a unique coderivation $\widehat{\alpha}\colon T^c(V)\to T^c(V)$ of degree $k$ such that
$\pi\widehat{\alpha}=\alpha$; we call $\widehat{\alpha}$ the Leibniz extension of $\alpha$, and its explicit formula is

\begin{equation}\label{equ.TLeibniz}
\begin{split}
&\widehat{\alpha}(v_{1}\otimes\cdots\otimes v_{n})\\
&\quad=\sum_{l=1}^n\sum_{i=0}^{n-l}(-1)^{k(\bar{v_{1}}+\cdots+\bar{v_{i}})}
v_{1}\otimes\cdots\otimes v_{i}\otimes
\alpha(v_{i+1}\otimes\cdots\otimes v_{i+l})\otimes\cdots\otimes v_{n},
\end{split}\end{equation}
for every $v_1,\ldots,v_n\in V$ homogeneous vectors; in particular, $\widehat{\alpha}(V^{\otimes n})\subset \bigoplus_{i=1}^n
V^{\otimes i}$. By linearity, the Leibniz extension $\widehat{\alpha}$ is defined for every $\alpha\in \Ge(V)$.

\medskip

The Leibniz extension allows us to define a pre-Lie product
\[ \Ge(V)\times \Ge(V)\to \Ge(V),\qquad (\alpha,\beta)\mapsto \alpha\bullet\beta:=\alpha\widehat{\beta}.\]
For $\alpha\in \Ge_h(V)$ and $\beta\in \Ge_k(V)$, according to \eqref{equ.TLeibniz} we can write 
$\alpha\bullet\beta=\sum_{i=1}^h\alpha\circ_i\beta$, where $\circ_1,\ldots,\circ_h$ are Gerstenhaber's insertion operations \cite[p.~275]{gerste}
 defined, for homogeneous entries, by the formula 
\begin{equation}\label{equ.circi}
\begin{split}
&(\alpha\circ_i\beta)(v_1,\ldots,v_{h+k-1})\\
&\quad=(-1)^{\bv{\beta}(\bv{v_1}+\cdots+\bv{v_{i-1}})}\,
\alpha(v_1,\ldots,v_{i-1},\beta(v_i,\ldots,v_{i+k-1}),v_{i+k},\ldots,v_{h+k-1}).
\end{split}\end{equation}

The proof that $(\Ge(V),\bullet)$ is a graded right pre-Lie algebra, i.e. that the associator
\[A(\alpha,\beta,\gamma)=(\alpha\bullet\beta)\bullet\gamma-\alpha\bullet(\beta\bullet\gamma),\qquad\alpha,\beta,\gamma\in \Ge(V)\]
is graded symmetric in the last two variables, is a completely straightforward consequence
of \eqref{equ.TLeibniz}, see e.g. \cite[p.~276]{gerste} and \cite{St93}.
Notice that if $\alpha\in \Ge_h(V)$ and  $\beta\in \Ge_k(V)$, then $\alpha\bullet\beta\in \Ge_{h+k-1}(V)$.

The graded commutator of $\bullet$, namely
\[ [\alpha,\beta]_{\Ge}=\alpha\bullet\beta-(-1)^{\bar{\alpha}\,\bar{\beta}}\beta\bullet\alpha,\]
is called the Gerstenhaber bracket.

\bigskip
\subsection{Associative extensions of \texorpdfstring{$A_{\infty}[1]$}{A-infinity[1]}-algebras}

Assume now that $B$ is an associative $\K$-algebra, concentrated in degree $0$ and possibly without unit, and denote
\[\mult\colon T^c(B)\to B,\qquad \mult(b_1\otimes\cdots\otimes b_n)=b_1\cdots b_n.\]

Denote by $\mathfrak{s}\colon T^c(V\otimes B)\to T^c(V)\otimes T^c(B)$ the injective reordering
map
\[ \mathfrak{s}((v_1\otimes b_1)\otimes \cdots \otimes(v_n\otimes b_n))=
(v_1\otimes \cdots\otimes v_n)\otimes (b_1\otimes \cdots\otimes b_n);\]
it is an isomorphism onto $\bigoplus_{n>0}V^{\otimes n}\otimes B^{\otimes n}$, and no Koszul signs appear since $B$ is concentrated in degree $0$.

\begin{lemma}\label{lem.LambdaB} In the above notation, the linear map
\[ E_B\colon \Ge(V)\to \Ge(V\otimes B),\qquad E_B(\phi)=(\phi\otimes \mult)\,\mathfrak{s},\]
is a morphism of graded pre-Lie algebras, that is
$E_B(\phi\bullet\psi)=E_B(\phi)\bullet E_B(\psi)$.
\end{lemma}

\begin{proof}  We first prove that
\begin{equation}\label{equ.E_BLeibniz}
(\Id_{T^c(V)}\otimes\mult)\,\mathfrak{s}
\, \widehat{E_B(\psi)}=(\widehat{\psi}\otimes\mult)\,\mathfrak{s}\colon T^c(V\otimes B)\to
T^c(V)\otimes B,
\end{equation}
for every $\psi\in \Ge(V)$; by linearity it is not restrictive to assume $\psi$ homogeneous of degree $k$.

Given a  sequence of homogeneous vectors $v_1,\ldots,v_n\in V$ and a sequence
$b_1,\ldots,b_n\in B$, we define $w_i=v_i\otimes b_i\in V\otimes B$  for every $i$ and
\[w=w_1\otimes\cdots\otimes w_n\in (V\otimes B)^{\otimes n},\qquad
b=b_1b_2\cdots b_n.\]

Since $\bar{w_i}=\bar{v_i}$ for every $i$, the explicit formula \eqref{equ.TLeibniz} gives
\[\begin{split}
\mathfrak{s}\widehat{E_B(\psi)}(w)=\sum_{l=1}^n\sum_{i=0}^{n-l}&(-1)^{k(\bar{v_1}+\cdots+\bar{v_i})}
(v_1\otimes\cdots\otimes v_i\otimes\psi(v_{i+1}\otimes\cdots\otimes v_{i+l})\otimes v_{i+l+1}\otimes\cdots\otimes v_n)\\
&\otimes(b_1\otimes\cdots\otimes b_i\otimes b_{i+1}\cdots b_{i+l}\otimes b_{i+l+1}\otimes\cdots\otimes b_n)
\end{split}\]
and therefore, since $B$ is associative, 
\[ (\Id_{T^c(V)}\otimes\mult)\mathfrak{s} \widehat{E_B(\psi)}(w)=\widehat{\psi}(v_1\otimes\cdots\otimes v_n)\otimes b=(\widehat{\psi}\otimes\mult)\mathfrak{s}(w).\]
Since the fully decomposable tensors $w$ as above generate
$T^c(V\otimes B)$, the equality \eqref{equ.E_BLeibniz} is proved.
Now
\[\begin{split} E_B(\phi)\bullet E_B(\psi)&=
E_B(\phi)\widehat{E_B(\psi)}=(\phi\otimes\Id_B)(\Id_{T^c(V)}\otimes \mult)\mathfrak{s} \widehat{E_B(\psi)}\\
&=(\phi\otimes\Id_B)(\widehat{\psi}\otimes\mult)\mathfrak{s}=
(\phi\widehat{\psi}\otimes\mult)\mathfrak{s}=E_B(\phi\widehat{\psi})\\
&=E_B(\phi\bullet{\psi}).\end{split}\]
\end{proof}

An $A_{\infty}[1]$-algebra is an $A_{\infty}$-algebra (see e.g. \cite{Ke01,LV}) with degrees shifted by $1$. Equivalently  an $A_{\infty}[1]$-algebra is
a pair $(V,\mu)$ where $V$ is a graded vector space and
$\mu\in \Ge(V)$ is an element of degree 1 such that $\widehat{\mu}$ is a codifferential in $T^c(V)$. Equivalently,  the pair  $(V,\mu)$ is an $A_{\infty}[1]$-algebra if
$\mu\bullet\mu=[\mu,\mu]_{\Ge}/2=0$.

Often,  an $A_{\infty}[1]$-algebra $(V,\mu)$ is written as
$(V,\mu_1,\mu_2,\mu_3,\ldots)$, where $\mu_n\in \Ge_n(V)$ for every $n$ and $\mu=\sum_{n=1}^\infty \mu_n$. Notice that the condition  $\mu\bullet\mu=0$ implies $\mu_1^2=0$ and hence 
$(V,\mu_1)$ is a differential graded vector space.
The $A_{\infty}[1]$-algebra $(V,\mu)$ is called minimal if $\mu_1=0$.

According to Lemma~\ref{lem.LambdaB}, for any associative algebra $B$ and every $A_{\infty}[1]$-algebra $(V,\mu_1,\mu_2,\ldots)$, the data
$(V\otimes B,E_B(\mu_1),E_B(\mu_2),\ldots)$ is an $A_{\infty}[1]$-algebra. We point out that, for every $A_{\infty}[1]$-algebra $(V,\mu)$, we have
\[(V\otimes B, E_B(\mu_1))=(V,\mu_1)\otimes (B,0),\qquad
H^*(V\otimes B, E_B(\mu_1))=
H^*(V,\mu_1)\otimes B;\]
in particular, if $(V,\mu)$ is minimal, then also $(V\otimes B,E_B(\mu))$ is minimal.

A morphism
$f\colon (V,\mu)\rightsquigarrow (V',\mu')$ of $A_{\infty}[1]$-algebras is an element
$f\in \Hom^0(T^c(V),V')$ such that its multiplicative extension $f_{\otimes}\colon (T^c(V),\widehat{\mu})\to (T^c(V'),\widehat{\mu'})$ is a morphism of differential graded coalgebras. This condition is equivalent to saying that $f\widehat{\mu}=\mu' f_{\otimes}$, while the composition of two morphisms $f\colon (V,\mu)\rightsquigarrow (V',\mu')$ and $g\colon (V',\mu')\rightsquigarrow (V'',\mu'')$ is given by
$g\circ f=g f_{\otimes}$. Notice that, with respect to this composition law, the identity morphism is
$\pi$. If $f_1\colon V\to V'$ is the linear component of $f$, then the condition 
$f\widehat{\mu}=\mu' f_{\otimes}$ implies that $f_1\colon (V,\mu_1)\to (V',\mu'_1)$ is a morphism of complexes. The morphism $f$ is called a quasi-isomorphism if $f_1$ induces an isomorphism in cohomology.

\begin{proposition}
For every pair $V,V'$ of graded vector spaces consider the map
\[ E_B\colon \Hom^0(T^c(V),V')\to \Hom^0(T^c(V\otimes B),V'\otimes B),\qquad E_B(f)=(f\otimes \mult)\,\mathfrak{s}.\]

If $f\colon (V,\mu)\rightsquigarrow (V',\mu')$ is a morphism of $A_{\infty}[1]$-algebras, then also
$E_B(f)\colon (V\otimes B,E_B(\mu))\rightsquigarrow (V'\otimes B,E_B(\mu'))$ is a morphism of
$A_{\infty}[1]$-algebras. Moreover, $E_B(-)$ commutes with compositions and
preserves identities and quasi-isomorphisms.
\end{proposition}

\begin{proof} Using the explicit formula \eqref{equ.Tmulti} it is easy to see that
\begin{equation}\label{equ.E_Bmulti}
(\Id_{T^c(V')}\otimes\mult)\,\mathfrak{s}\, (E_B(f))_{\otimes}=(f_{\otimes}\otimes\mult)\,\mathfrak{s}
\end{equation}
for every $f\in \Hom^0(T^c(V),V')$.

If $f\colon (V,\mu)\rightsquigarrow (V',\mu')$ is a morphism of $A_{\infty}[1]$-algebras
then $f\widehat{\mu}=\mu'f_{\otimes}$ and Formulas~\eqref{equ.E_BLeibniz}, \eqref{equ.E_Bmulti} give
\[\begin{split} E_B(f)\widehat{E_B(\mu)}&=(f\otimes\Id_B)(\Id_{T^c(V)}\otimes\mult)\mathfrak{s}
\widehat{E_B(\mu)}\\
&=(f\otimes\Id_B)(\widehat{\mu}\otimes\mult)\mathfrak{s}=
(f\widehat{\mu}\otimes\mult)\mathfrak{s},\end{split}
\]
\[\begin{split} E_B(\mu')(E_B(f))_{\otimes}&=(\mu'\otimes\Id_B)(\Id_{T^c(V')}\otimes\mult)\mathfrak{s}
(E_B(f))_{\otimes}\\
&=(\mu'\otimes\Id_B)(f_{\otimes}\otimes\mult)\mathfrak{s}=
(\mu' f_{\otimes}\otimes\mult)\mathfrak{s}\end{split}\]
and therefore $E_B(f)\widehat{E_B(\mu)}=E_B(\mu')(E_B(f))_{\otimes}$.

If  $g\colon (V',\mu')\rightsquigarrow (V'',\mu'')$ is another
morphism of $A_{\infty}[1]$-algebras
then
\[ E_B(g)\circ E_B(f)=E_B(g)(E_B(f))_{\otimes}=(g\otimes \Id_B)(\Id_{T^c(V')}\otimes \mult)\mathfrak{s}
(E_B(f))_{\otimes}\]
\[=(g\otimes \Id_B)(f_{\otimes}\otimes\mult)\mathfrak{s}=(gf_{\otimes}\otimes\mult)\mathfrak{s}=E_B(gf_{\otimes})=E_B(g\circ f).\]
It is clear from the definition that $E_B(\pi)=\pi$.
Finally, if $f$ is a quasi-isomorphism, i.e., if its linear component $f_1\colon (V,\mu_1)\to (V',\mu'_1)$ is a quasi-isomorphism of complexes, then the linear component of $E_B(f)$ is
$E_B(f_1)=f_1\otimes\Id_B$, which is a quasi-isomorphism by K\"unneth formula.
\end{proof}

\medskip
\subsection{Symmetrization}
As above, following \cite{LMDT},
for a graded vector space $V$ we denote by:
\begin{itemize}

\item $S^c(V)=\bigoplus_{n>0}V^{\odot n}$ the reduced symmetric  coalgebra generated by
$V$ and by $\pi\colon S^c(V)\to V$ the projection on the first direct summand;

\item $N\colon S^c(V)\to T^c(V)$ the injective morphism of graded coalgebras given by
\[N(v_1\odo\cdots\odo v_p)=\sum_{\tau\in S_p}\epsilon(\tau)\,v_{\tau(1)}\otimes\cdots\otimes v_{\tau(p)},\]
where $\epsilon(\tau)$ is the Koszul sign and $S_p$ is the symmetric group of permutations of
$\{1,\ldots,p\}$.

\item $\NR(V)=\Hom^*(S^c(V),V)=\prod_{h=1}^\infty \NR_h(V)$, where  $\NR_h(V)=\Hom^*(V^{\odot h},V)$.

\end{itemize}

As for the reduced tensor coalgebra, both morphisms and coderivations of reduced symmetric  coalgebras are uniquely determined by their left composition with $\pi$.

\begin{lemma}\label{lem.pippo}
For every pair of graded vector spaces $U,V$ and every map $f\in \Hom^0(S^c(U),V)$, there exists a unique morphism of graded coalgebras $f_{\odot}\colon S^c(U)\to S^c(V)$ such that
$\pi f_{\odot}=f$; if  $f=gN$ for some $g\in \Hom^0(T^c(U),V)$, then
$f_{\odot}$ is the unique morphism of coalgebras
such that $Nf_{\odot}=g_{\otimes}N$.

In particular, for every morphism of graded coalgebras
$G\colon T^c(U)\to T^c(V)$ there exists a unique morphism of graded coalgebras
$F\colon S^c(U)\to S^c(V)$ such that $NF=GN$.
\end{lemma}

\begin{proof} See, e.g.,
\cite[Ch. 11]{LMDT}.\end{proof}

\begin{lemma}\label{lem.coderinS} For every graded vector space $V$ and every
$\beta\in \NR(V)=\Hom^*(S^c(V),V)$ there exists  a unique coderivation $\widehat{\beta}\colon S^c(V)\to S^c(V)$ such that $\pi\widehat{\beta}=\beta$. If $\beta=\alpha N$ for some
$\alpha\in \Hom^*(T^c(V),V)$, then $\widehat{\beta}$ is the unique coderivation of $S^c(V)$ such that
\[ N\,\widehat{\beta}=\widehat{\alpha}\, N\colon S^c(V)\to T^c(V).\]
\end{lemma}

\begin{proof} See, e.g., \cite[Lem. 11.4.4]{LMDT} and \cite[Cor.~11.5.9]{LMDT}.
\end{proof}

Using Lemma~\ref{lem.coderinS} we can define the product
\[ \NR(V)\times \NR(V)\to \NR(V),\qquad (\alpha,\beta)\mapsto \alpha\bullet\beta:=\alpha\widehat{\beta}.\]

\begin{lemma}\label{lem.SpreLie}  For every graded vector space $V$, the transpose map
\[ N^{\vee}\colon \Ge(V)\to \NR(V),\qquad N^{\vee}(\alpha)=\alpha N,\]
commutes with $\bullet$-products, i.e.,
$N^{\vee}(\alpha_1\bullet \alpha_2)=N^{\vee}(\alpha_1)\bullet N^{\vee}(\alpha_2)$.

Thus  $(\NR(V),\bullet)$ is a graded right pre-Lie algebra
and $N^{\vee}$ is a surjective morphism of graded pre-Lie algebras.
\end{lemma}

\begin{proof} By Lemma~\ref{lem.coderinS} we have $N\widehat{\alpha_2 N}=\widehat{\alpha_2}N$ and then
\[ N^\vee(\alpha_1\bullet \alpha_2)=\alpha_1\widehat{\alpha_2}N=\alpha_1 N \widehat{\alpha_2 N}=(\alpha_1 N)\bullet(\alpha_2 N).\]
The map $N^\vee$ is surjective since $N$ is injective, see also Remark~\ref{rem.CS} below. Therefore the pre-Lie identity in $\Ge(V)$ implies the pre-Lie identity in $\NR(V)$.
\end{proof}

The graded commutator of the pre-Lie product $\bullet$ on $\NR(V)$ is called the Nijenhuis--Richardson bracket \cite{NR66,NR67}:
\[ [-,-]_{\NR}\colon \NR(V)\times \NR(V)\to \NR(V),\qquad [\alpha,\beta]_{\NR}=\alpha\bullet\beta-(-1)^{\bar{\alpha}\,\bar{\beta}}\beta\bullet\alpha.\]

\begin{remark}\label{rem.CS}
For every $p>0$ consider the morphism of graded vector spaces
\[ P\colon V^{\otimes p}\to V^{\odot p},\quad P(v_1\otimes\cdots\otimes v_p)=\frac{1}{p!}
v_1\odot\cdots\odot v_p.\]
Then $PN$ is the identity on $V^{\odot p}$. Denoting by
\[P^\vee\colon \Hom^*(V^{\odot p},V)\to \Hom^*(V^{\otimes p},V),\qquad P^\vee(\varphi)=\varphi P,\]
its transpose and $R=P^\vee N^\vee$, we have that $N^\vee P^\vee$ is the identity, and
$R$ is the Reynolds operator for the
left action of $S_p$ on $\Hom^*(V^{\otimes p},V)$ given by place permutation:
\[ (\tau\cdot \varphi)(v_1,\ldots,v_p)=\epsilon(\tau)\varphi(v_{\tau(1)},\ldots,v_{\tau(p)}),\qquad \tau\in S_p,\]
\[ (R\varphi)(v_1,\ldots,v_p)=\frac{1}{p!}\sum_{\tau\in S_p}\epsilon(\tau)\varphi(v_{\tau(1)},\ldots,v_{\tau(p)}).\]

Therefore $R^2=R$, $N^\vee=N^\vee R$ and, given $\varphi\in \Hom^*(V^{\otimes p},V)$, we have:
\begin{enumerate}
\item $\varphi$ is $S_p$-invariant if and only if $\varphi=R(\varphi)$;
\item $N^\vee\varphi=0$ if and only if $R(\varphi)=0$.
\end{enumerate}
\end{remark}

\bigskip
Recall that an
$L_{\infty}[1]$-algebra is a pair $(V,q)$, where $q\in \NR(V)$ is an element of degree 1 such that $\frac{1}{2}[q,q]_{\NR}=q\bullet q=0$.  As in the case of
$A_{\infty}[1]$-algebras,  quite often an $L_{\infty}[1]$-algebra
$(V,q)$ is written as
$(V,q_1,q_2,q_3,\ldots)$, where $q_n\in \NR_n(V)$ and
$q=\sum_{n=1}^\infty q_n$. A morphism $g\colon (V,q)\rightsquigarrow (V',q')$ of
$L_{\infty}[1]$-algebras is a map $g\in \Hom^0(S^c(V),V')$ such that
$q'g_{\odot}=g\widehat{q}$, that is $g_{\odot}$ is a morphism of differential graded coalgebras. Composition  is defined by the formula $g'\circ g=g'g_{\odot}$.

The symmetrization map $N^\vee$ acts as a functor from the category of 
$A_{\infty}[1]$-algebras to the category of $L_{\infty}[1]$-algebras. This is well known \cite{LM} and very easy to see. In fact, if
$(V,\mu)$ is an $A_{\infty}[1]$-algebra, then $(V,N^\vee\mu)$ is an $L_{\infty}[1]$-algebra
by Lemma~\ref{lem.SpreLie}. If $f\colon (V,\mu)\rightsquigarrow (V',\mu')$ is a morphism of $A_{\infty}[1]$-algebras, and $g=N^\vee(f)=fN$ then
$g\widehat{\mu N}=fN \widehat{\mu N}=f \widehat{\mu} N$ by Lemma~\ref{lem.coderinS}.
On the other hand, Lemma~\ref{lem.pippo} gives $N^\vee{\mu'} g_{\odot}=\mu'\, Ng_{\odot}=\mu' f_{\otimes}N$, and then
$N^\vee(f)$ is a morphism of $L_{\infty}[1]$-algebras. The fact that $N^\vee$ commutes with compositions follows immediately from Lemma~\ref{lem.pippo}.
Moreover $N^\vee(\pi)=\pi$, and $N^\vee$ does not change linear components, i.e.,
$(N^\vee\mu)_1=\mu_1$ and $(N^\vee f)_1=f_1$; hence also $N^\vee$ preserves minimality and
quasi-isomorphisms.

Summarizing, we have proved the following proposition about the main properties of the composite functor $\Lambda_B=N^\vee\circ E_B$.

\begin{proposition}\label{prop.lieficationB}
Let $B$ be a fixed associative algebra concentrated in degree $0$, possibly without unit. The morphism of
graded vector spaces
\[ \Lambda_B\colon \Hom^*(T^c(V),W)\to \Hom^*(S^c(V\otimes B),W\otimes B),\quad
\Lambda_B(f)=(f\otimes \mult)\mathfrak{s}N,\]
restricts to a functor from the category of $A_{\infty}[1]$-algebras to the category of
$L_{\infty}[1]$-algebras, namely
\begin{enumerate}
\item $\Lambda_B(V,\mu)=(V\otimes B,\Lambda_B(\mu))$ on objects,
\item $\Lambda_B(f)$ on morphisms.
\end{enumerate}
This functor preserves minimality and quasi-isomorphisms.
\end{proposition}

\begin{notation} For notational simplicity, from now on we shall write $E_n$ for 
$E_{M_n}$ and $\Lambda_n$ for 
$\Lambda_{M_n}$.
\end{notation}

\bigskip
\section{An application of invariant theory of \texorpdfstring{$n\times n$}{n x n} matrices}
\label{sec.invariant}

Let $n$ be a fixed positive integer and denote $GL_n=GL_n(\K)$ and $\mathfrak{g}=\gl_n(\K)$. The group $GL_n$ acts on $M_n$ by conjugation $g\cdot X=gXg^{-1}$; this action extends canonically to an action on $M^{\otimes p}_n$ by the formula
\[ g\cdot(X_1\otimes \cdots\otimes X_p)=(g\cdot X_1)\otimes \cdots\otimes (g\cdot X_p)\]
and more generally on every space $\Hom(M^{\otimes p}_n,M^{\otimes q}_n)$, $p,q\ge 0$, by the formula
\[ (g\cdot \varphi)(X_1,\ldots,X_p)=g\cdot \varphi(g^{-1}\cdot X_1,\ldots,g^{-1}\cdot X_p),\quad \varphi\in \Hom(M^{\otimes p}_n,M^{\otimes q}_n),\]
and we denote by $\Hom(M^{\otimes p}_n,M^{\otimes q}_n)^{GL_n}$ the subspace of $GL_n$-invariants.

Since $(X,Y)\mapsto \Tr(XY)$ is a perfect pairing on the finite dimensional vector space $M_n$, the linear map
\[F\colon \Hom(M^{\otimes p}_n,M_n)\to \Hom(M^{\otimes (p+1)}_n,\K),\quad
(F\varphi)(X_0,\ldots,X_p)=\Tr(X_0\varphi(X_1,\ldots,X_p)),\]
is a $GL_n$-equivariant isomorphism of vector spaces.

The Lie algebra $\mathfrak{g}$ acts on $M_n$ by commutators and on $M^{\otimes p}_n$ by derivations; as above we denote by $\Hom(M^{\otimes p}_n,M^{\otimes q}_n)^\mathfrak{g}$ the subspace of
$\mathfrak{g}$-invariants: notice that  an element
$\varphi\in \Hom(M^{\otimes p}_n,M_n)$ is $\mathfrak{g}$-invariant if and only if
\[ [Y,\varphi(X_1,\ldots,X_p)]=\sum_{i=1}^p\varphi(X_1,\ldots,[Y,X_i],\ldots,X_p),\]
for every $Y\in \mathfrak{g}$ and every $X_1,\ldots,X_p\in M_n$.

We have
\[ \Hom(M^{\otimes p}_n,M_n)^{GL_n}=\Hom(M^{\otimes p}_n,M_n)^\mathfrak{g}.\]
When $\K$ is algebraically closed, this follows from general facts about rational representations of connected affine groups over fields of characteristic 0 (see e.g.\ \cite[Lem. 7.4]{Borel}).
The general case follows from this one, since both spaces of invariants are defined by linear equations with coefficients in $\K$, and hence commute with the extension of scalars to an algebraic closure $\overline{\K}$, and $GL_n(\K)$ is Zariski dense in $GL_n(\overline{\K})$, $\K$ being infinite.

If $n\ge 2$, since $\mathfrak{sl}_n(\K)$ is semisimple and the identity matrix in $\mathfrak{g}$ acts trivially, the $\mathfrak{g}$-module $\Hom(M^{\otimes p}_n,M_n)$ is a direct sum of irreducible submodules by Weyl's theorem, see e.g. \cite{Chevalley} or \cite[Thm. III.8]{Jac62}; for $n=1$ the action of $\mathfrak{g}$ is trivial.

Since $\mathfrak{g}\cdot U=U$ for every irreducible $\mathfrak{g}$-module $U$ with nontrivial action, for every $p$ we have a direct sum decomposition
\[ \Hom(M^{\otimes p}_n,M_n)=\Hom(M^{\otimes p}_n,M_n)^\mathfrak{g}\oplus \mathfrak{g}\cdot \Hom(M^{\otimes p}_n,M_n).\]

\begin{notation} For every positive integer $p$ denote by $S_{[p]}$ the group of permutations of $\{0,1,\ldots,p\}$. Given $\tau\in S_p$ we denote by
$\tilde{\tau}\in S_{[p]}$ its extension with $\tilde{\tau}(0)=0$. Given $\sigma\in S_{[p]}$ we denote by $c(\sigma)$ the number of cycles of $\sigma$, including cycles of length one.  We denote by $\xi_p\in S_{[p]}$ the
permutation $\xi_p(i)\equiv i+1 \pmod{p+1}$, i.e. the $(p+1)$-cycle
$\xi_p=(0\, 1\,\cdots\, p)$.
\end{notation}

\begin{definition}\label{def.sigmacicli}
Given $\sigma\in S_{[p]}$, write its cycle decomposition, including cycles of length one, as
$\sigma=(0\, i_1\,\cdots\,i_k)(j_1\,\cdots\,j_r)\cdots (t_1\,\cdots\,t_s)$, with $k\ge 0$.
Define the operator $T(\sigma)\in \Hom(M^{\otimes p}_n,M_n)$ by the formula
\[ T(\sigma)(X_1,\ldots,X_p)=X_{i_1}\cdots X_{i_k}\Tr(X_{j_1}\cdots X_{j_r})\cdots \Tr(X_{t_1}\cdots X_{t_s}),\quad X_i\in M_n,\]
where $X_{i_1}\cdots X_{i_k}=I$ is the identity matrix if $k=0$.
Since the trace is invariant under cyclic permutations, $T(\sigma)$ is well defined.
\end{definition}

The following result is an easy consequence of the first and second fundamental theorems for $GL_n$, see e.g. \cite{For91,Pr76,Pr07,Ra74} and \cite[Ch. 9]{Lo98}.

\begin{theorem}\label{thm.fst}
The elements $T(\sigma)$, $\sigma\in S_{[p]}$, span the vector space $\Hom(M^{\otimes p}_n,M_n)^{GL_n}$; they are linearly independent if and only
if $p\le n-1$. For $p=n$, the elements $T(\sigma)$, $\sigma\not=\Id$, are linearly independent.
\end{theorem}
\begin{proof}
Notice that $F(T(\sigma))(X_0,\ldots,X_p)$ is the product, over all the cycles $(i\,\sigma(i)\,\cdots\,\sigma^{m}(i))$ of $\sigma$, of the traces $\Tr(X_iX_{\sigma(i)}\cdots X_{\sigma^m(i)})$.
Thus the statement is an immediate consequence of the analogous result \cite[Thm. 9.1.3 and Prop. 9.2.2]{Lo98} for the operators $F(T(\sigma))\in \Hom(M^{\otimes (p+1)}_n,\K)$.
For $p=n$, by the second fundamental theorem the kernel of the linear map $\K[S_{[n]}]\to \Hom(M^{\otimes (n+1)}_n,\K)$, $\sigma\mapsto F(T(\sigma))$, is spanned by the antisymmetrizer $\sum_{\sigma}\sgn(\sigma)\sigma$, in which every permutation appears with nonzero coefficient.
\end{proof}

Thus, denoting by
\[ I^p_h=\Span\{T(\sigma)\mid \sigma\in S_{[p]},\, c(\sigma)=h+1\},\]
we have:
\begin{enumerate}
\item $\Hom(M^{\otimes p}_n,M_n)^{GL_n}=\sum_{h=0}^{p}I^p_h$ for every $p\ge 1$;
\item $\Hom(M^{\otimes p}_n,M_n)^{GL_n}=\bigoplus_{h=0}^{p}I^p_h$ for every $p=1,\ldots,n-1$.
\end{enumerate}\medskip

The place permutation action of $S_p$ on $\Hom(M^{\otimes p}_n,M_n)$
\[ (\tau\cdot \varphi)(X_1,\ldots,X_p)=\varphi(X_{\tau(1)},\ldots,X_{\tau(p)}),\qquad \tau\in S_p,\]
commutes with the actions of $GL_n$ and $\mathfrak{g}$.

\begin{lemma}\label{lem.azionesuTsigma}
In the notation above, for every $\sigma\in S_{[p]}$ and $\tau\in S_p$ we have
$\tau\cdot T(\sigma)=T(\tilde{\tau}\sigma\tilde{\tau}^{-1})$. In particular,
the subspace $I_h^p$ is $S_p$-invariant for every $h$.
\end{lemma}

\begin{proof} Let  $\sigma$ be as in Definition~\ref{def.sigmacicli}, then the cycle decomposition of $\tilde{\tau}\sigma\tilde{\tau}^{-1}$ is
\[ \tilde{\tau}\sigma\tilde{\tau}^{-1}=(0\, \tau(i_1)\,\cdots\,\tau(i_k))(\tau(j_1)\,\cdots\,\tau(j_r))\cdots (\tau(t_1)\,\cdots\,\tau(t_s)).\]
\end{proof}

\begin{lemma}\label{lem.AL} 
In the notation above, 
the sequence of $p!$ operators $\tau\cdot T(\xi_p)$, $\tau\in S_p$, is a basis of $I^p_0$ if and only if $p<2n$.
\end{lemma}

\begin{proof} 
By Lemma~\ref{lem.azionesuTsigma} we have
$\tilde{\tau}\xi_p\tilde{\tau}^{-1}=(0\,\tau(1)\,\cdots\,\tau(p))$. Since every $(p+1)$-cycle in $S_{[p]}$ can be written in a unique way in this form, we have
$\{\tau\cdot T(\xi_p)\mid \tau\in S_p\}=\{T(\sigma)\mid \sigma\in S_{[p]},\, c(\sigma)=1\}$ and then the operators $\tau\cdot T(\xi_p)$ generate $I_0^p$.
 
Every linear relation among the operators $\tau\cdot T(\xi_p)$, $\tau\in S_p$, is the same as a multilinear polynomial identity of degree $p$ for $M_n$, and 
there are no such identities for $p<2n$,  see \cite{AL50}: in fact, given a nontrivial multilinear polynomial of degree $p\le 2n-1$, up to renaming the variables we may assume that the coefficient of $x_1x_2\cdots x_p$ is nonzero, and the evaluation at the first $p$ terms of the sequence $e_{11},e_{12},e_{22},e_{23},\ldots,e_{n-1,n},e_{nn}$ of elementary matrices is different from $0$ \cite[Sec. 2]{For91}.
Conversely,  the Amitsur--Levitzki identity 
\cite{AL50,For91,Lo98,Pr15,Ros76} 
\begin{equation}\label{equ.AL} 
\sum_{\sigma\in S_{2n}}\sgn(\sigma)X_{\sigma(1)}\cdots X_{\sigma(2n)}=0,\end{equation}
where $X_1,\ldots,X_{2n}$ are $n\times n$ matrices with coefficients in a commutative ring,  
gives nontrivial relations for $p=2n$. For $p>2n$ it is sufficient to multiply \eqref{equ.AL} on the  right by $X_{2n+1}\cdots X_p$.
\end{proof}

It is not difficult to prove that the set $\bigcup_p\{T(\sigma)\mid \sigma\in S_{[p]}\}$ is closed, up to powers of $n=\Tr(I)$, under Gerstenhaber's insertion operations \eqref{equ.circi}
\[ \circ_i\colon \Hom(M^{\otimes h}_n,M_n)\times \Hom(M^{\otimes k}_n,M_n)\to \Hom(M^{\otimes (h+k-1)}_n,M_n),\quad i=1,\ldots,h,\]
\[ \varphi\circ_i\psi(X_1,\ldots,X_{h+k-1})=\varphi(X_1,\ldots,X_{i-1},\psi(X_i,\ldots,X_{i+k-1}),X_{i+k},\ldots,X_{h+k-1}).\]
%More precisely, for $\sigma\in S_{[p]}$ and $\rho\in S_{[q+1]}$ we have
%$T(\sigma)\circ_i T(\rho)=n^{\varepsilon}\,T(\sigma')$ for some $\sigma'\in S_{[p+q]}$
%with $c(\sigma')=c(\sigma)+c(\rho)-1-\varepsilon$, where $\varepsilon=1$ if
%$\sigma(i)=i$ and $\rho(0)=0$, and $\varepsilon=0$ otherwise.

Here we prove this fact in a particular case that is completely sufficient for our purposes.

\begin{lemma}\label{lem.inserzione}
For every $p,q\ge 1$ and every $\sigma\in S_{[p]}$ there exist $\sigma_i',\sigma_j''\in S_{[p+q-1]}$, with $i=1,\ldots,q$ and $j=1,\ldots,p$, such that:
\begin{enumerate}
\item $c(\sigma_i')=c(\sigma_j'')=c(\sigma)$,
\item $T(\xi_q)\circ_iT(\sigma)=T(\sigma_i')$ and $T(\sigma)\circ_jT(\xi_q)=T(\sigma_j'')$.
\end{enumerate}
In particular, we have $T(\xi_q)\circ_i I^p_h\subset I^{p+q-1}_h$
and $I^p_h\circ_j T(\xi_q)\subset I^{p+q-1}_h$ for every $h=0,\ldots,p$, every $i=1,\ldots,q$ and every $j=1,\ldots,p$.
\end{lemma}

\begin{proof} Given $\varphi\in \Hom(M^{\otimes a}_n,M_n)$, $\psi\in \Hom(M^{\otimes (b+1)}_n,M_n)$ and
$i=1,\ldots,a$, we notice that for every $\tau\in S_a$, there exists $\tau'\in S_{a+b}$ such that
\[ (\tau\cdot\varphi)\circ_i\psi=\tau'\cdot (\varphi\circ_{\tau^{-1}(i)} \psi).\]
Similarly, for every $\eta\in S_{b+1}$ there exists $\eta'\in S_{a+b}$ such that
\[ \varphi\circ_i(\eta\cdot \psi)=\eta'\cdot (\varphi\circ_{i} \psi).\]
Therefore, according to Lemma~\ref{lem.azionesuTsigma} it is sufficient to give a proof in the case
where the cycle decomposition of $\sigma$ is
$\sigma=(0\, 1\,\cdots\, k_1)(k_1+1\, k_1+2\, \cdots\,k_2)\cdots (k_{c(\sigma)-1}+1\,\cdots\,p)$, where it is trivial to verify items 1 and 2, since $T(\xi_q)(X_1,\ldots,X_q)=X_1\cdots X_q$.
\end{proof}

Assume now that $V$ is a graded vector space and denote for simplicity $W=V\otimes M_n$.

For every positive integer $r$, since $M_n$ is finite dimensional, we have a natural identification  
\begin{equation}\label{equ.tensordec}
\Hom^*(W^{\otimes r},W)=\Hom^*(V^{\otimes r},V)\otimes\Hom(M^{\otimes r}_n,M_n),
\end{equation}
determined by the equalities
\[(\psi\otimes T)(v_1\otimes X_1,\ldots,v_r\otimes X_r)=\psi(v_1,\ldots,v_r)\otimes T(X_1,\ldots,X_r),\]
for every $T\in \Hom(M^{\otimes r}_n,M_n)$, $\psi\in \Hom^*(V^{\otimes r},V)$, $v_1,\ldots,v_r\in V$ and $X_1,\ldots,X_r$ in $M_n$; since  $M_n$ is concentrated in degree $0$,  all Koszul signs are equal to $+1$.
Under this identification the map  
$E_n\colon \Hom^*(V^{\otimes r},V)\to \Hom^*(W^{\otimes r},W)$ becomes $E_n(\psi)=\psi\otimes T(\xi_r)$.  

The identification \eqref{equ.tensordec} commutes with the place permutation actions of $S_r$, see Remark~\ref{rem.CS}:
\[ \tau\cdot(\psi\otimes T)=(\tau\cdot\psi)\otimes (\tau\cdot T),\qquad \tau\in S_r.\]
In particular, the Reynolds operator  on
$\Hom^*(W^{\otimes r},W)$ becomes  
\[ R(\psi\otimes T)=\frac{1}{r!}\sum_{\tau\in S_r}(\tau\cdot \psi)\otimes (\tau\cdot T).\]

\begin{corollary}\label{cor.amitsur} 
The linear map 
\[ \Lambda_n\colon \Hom^*(V^{\otimes p},V)\to \Hom^*((V\otimes M_n)^{\odot p},V\otimes M_n)\]
is injective for every  $p<2n$.
\end{corollary}

\begin{proof} By Remark~\ref{rem.CS} we have 
$\Lambda_n(\varphi)=0$ if and only if 
\[ RE_n(\varphi)=R(\varphi\otimes T(\xi_p))=\frac{1}{p!}\sum_{\tau\in S_p}
(\tau\cdot \varphi)\otimes (\tau\cdot T(\xi_p))=0,\]
and the conclusion follows from Lemma~\ref{lem.AL}. 
Example~\ref{ex.nonformal} below shows that the bound $p<2n$ is sharp.
\end{proof}

\begin{theorem}\label{thm.LQT} Let $V$ be a graded vector space, $2\le q\le p\le n$ integers and
$\mu$ a homogeneous element of  $\Ge_q(V)=\Hom^*(V^{\otimes q},V)$.
Let $\varphi\in \Ge_p(V)$ and
$\alpha\in \NR_{p-q+1}(V\otimes M_n)$ be homogeneous elements such that $\Lambda_n(\varphi)=[\Lambda_n(\mu),\alpha]_{\NR}$; then there exists $\beta\in \Ge_{p-q+1}(V)$ homogeneous of degree $\bar{\beta}=\bar{\varphi}-\bar{\mu}$ such that $\varphi=[\mu,\beta]_{\Ge}$.
\end{theorem}

\begin{proof}
This proof follows the ideas of \cite{LQ84,Ts83}, see also \cite[Ch. 10]{Lo98}. 
We can clearly assume $\bar{\alpha}=\bar{\varphi}-\bar{\mu}$, otherwise $\varphi=0$ by Corollary~\ref{cor.amitsur}, and the result is trivial.
As above denote  $W=V\otimes M_n$ and $l=p-q+1$; notice that $1\le l\le p-1\le n-1$, since $2\le q\le p\le n$.
For every $r>0$ denote by
\[R\colon \Hom^*(W^{\otimes r},W)\to \Hom^*(W^{\otimes r},W)^{S_r}\]
the Reynolds operator (Remark~\ref{rem.CS}) and let
$\gamma=P^\vee(\alpha)\in \Hom^{\bar{\alpha}}(W^{\otimes l},W)^{S_l}$, so that $N^\vee(\gamma)=\alpha$ and $R(\gamma)=\gamma$.
Since $N^\vee$ is a morphism of graded Lie algebras
and
$\Lambda_n=N^\vee E_n$,
the condition
$\Lambda_n(\varphi)=[\Lambda_n(\mu),\alpha]_{\NR}$ can be written in terms of Gerstenhaber bracket
as $N^\vee(E_n(\varphi)-[E_n(\mu),\gamma]_{\Ge})=0$ or, equivalently, as
\begin{equation}\label{equ.Rcondition}
RE_n(\varphi)=R[E_n(\mu),\gamma]_{\Ge}.
\end{equation}

The Lie algebra
$\mathfrak{g}$ acts on
$W=V\otimes M_n$ by commutators on the factor $M_n$, and, by transport of structure, on the
reduced tensor coalgebra $T^c(W)$ by coderivations of degree $0$, and on the graded Lie algebra
$(\Ge(W),[-,-]_{\Ge})\cong\Coder^*(T^c(W),T^c(W))$
by inner derivations of degree $0$: more precisely, $X\cdot \psi=[\theta_X,\psi]_{\Ge}$, where $\theta_X\in \Ge_1(W)$ is defined by $\theta_X(v\otimes Y)=v\otimes[X,Y]$.

It is plain that \eqref{equ.tensordec} is also an identification of 
$\mathfrak{g}$-modules. According to the definition of $E_n$, under this identification we have $E_n(\psi)=\psi\otimes T(\xi_r)$ for every $\psi\in \Ge_r(V)$; in particular
\[ E_n(\varphi)=\varphi\otimes T(\xi_p),\qquad E_n(\mu)=\mu\otimes T(\xi_q).\]

We first prove that it is not restrictive to assume
$\gamma\in \Hom^*(W^{\otimes l},W)^\mathfrak{g}$.
The  identification \eqref{equ.tensordec} commutes with the action of $\mathfrak{g}$; in particular, for every $r$ we have
\[\Hom^*(W^{\otimes r},W)^\mathfrak{g}=\Hom^*(V^{\otimes r},V)\otimes\Hom(M^{\otimes r}_n,M_n)^{\mathfrak{g}}.\]
Since $\Hom(M^{\otimes r}_n,M_n)=\Hom(M^{\otimes r}_n,M_n)^{\mathfrak{g}}\oplus \mathfrak{g}\cdot
\Hom(M^{\otimes r}_n,M_n)$,
there exists a $\mathfrak{g}$-equivariant projection
\[\varrho\colon \Hom^*(W^{\otimes r},W)\to \Hom^*(W^{\otimes r},W)^\mathfrak{g}\]
with kernel $\mathfrak{g}\cdot \Hom^*(W^{\otimes r},W)$. Every $\mathfrak{g}$-equivariant linear map between two $\mathfrak{g}$-modules of this type commutes with $\varrho$, since it preserves both the subspaces of invariants and the subspaces $\mathfrak{g}\cdot(-)$.
Since $E_n(\mu)$ is $\mathfrak{g}$-invariant, the map $[E_n(\mu),-]_{\Ge}$ is $\mathfrak{g}$-equivariant, and then
$\varrho[E_n(\mu),\gamma]_{\Ge}=[E_n(\mu),\varrho(\gamma)]_{\Ge}$.
Since the actions of $\mathfrak{g}$ and $S_r$ commute, also $R$ is $\mathfrak{g}$-equivariant and $R\varrho=\varrho R$. Finally, $E_n(\varphi)$ is $\mathfrak{g}$-invariant and then, applying $\varrho$ to both sides of \eqref{equ.Rcondition}, we get
\[ RE_n(\varphi)=\varrho RE_n(\varphi)=\varrho R[E_n(\mu),\gamma]_{\Ge}=R[E_n(\mu),\varrho(\gamma)]_{\Ge}.\]
Moreover, $\varrho(\gamma)$ is $S_l$-invariant, since $R\varrho(\gamma)=\varrho R(\gamma)=\varrho(\gamma)$.

Thus, possibly replacing $\gamma$ with $\varrho(\gamma)$ we may assume that
$\gamma$ is both $\mathfrak{g}$-invariant and $S_l$-invariant. Therefore, since $l<n$, by Theorem~\ref{thm.fst} we can write in a unique way
\[ \gamma=\gamma_0+\cdots+\gamma_l,\qquad
\gamma_h=\sum_{\sigma\in S_{[l]},\, c(\sigma)=h+1}\gamma_\sigma\otimes T(\sigma)\in \Hom^*(V^{\otimes l},V)\otimes I^l_h,\]
with $\gamma_\sigma\in \Hom^*(V^{\otimes l},V)$.
 Since every $I^l_h$ is $S_l$-invariant by Lemma~\ref{lem.azionesuTsigma} and the above decomposition is unique, every $\gamma_h$ is $S_l$-invariant.

The identification \eqref{equ.tensordec} commutes
with   Gerstenhaber's insertion operations; more precisely
\[ (\psi\otimes T)\circ_i(\psi'\otimes T')=(\psi\circ_i\psi')\otimes (T\circ_i T'),\]
where, on graded vector spaces, the operations $\circ_i$ include the Koszul signs of \eqref{equ.circi}, so that $\alpha\bullet\beta=\sum_i\alpha\circ_i\beta$.
Since, by Lemma~\ref{lem.inserzione}, the insertion operations with $T(\xi_q)$ preserve the number of cycles, we have
\[ [E_n(\mu),\gamma_h]_{\Ge}\in \Hom^*(V^{\otimes p},V)\otimes I^p_h\]
for every $h=0,\ldots, l$, and then also $R[E_n(\mu),\gamma_h]_{\Ge}\in \Hom^*(V^{\otimes p},V)\otimes I^p_h$, since $I^p_h$ is $S_p$-invariant. Similarly, $RE_n(\varphi)\in \Hom^*(V^{\otimes p},V)\otimes I^p_0$.
Since $l+1\le p\le n$, by Theorem~\ref{thm.fst} the operators
\[\{T(\sigma)\mid \sigma\in S_{[p]},\ c(\sigma)\le l+1\}\]
are linearly independent (for $p=n$ notice that $c(\Id)=p+1>l+1$); hence the sum $\sum_{h=0}^{l}I^p_h$ is direct and
the equality \eqref{equ.Rcondition} implies
$RE_n(\varphi)=R[E_n(\mu),\gamma_0]_{\Ge}$.

Thus, possibly replacing $\gamma$ with $\gamma_0$ we can assume
$\gamma\in (\Hom^*(V^{\otimes l},V)\otimes I^l_0)^{S_l}$. Since $l\le n-1$, by Lemma~\ref{lem.AL} the operators $\tau\cdot T(\xi_l)$, $\tau\in S_l$, are a basis of $I^l_0$, and then we can write in a unique way
$\gamma=\sum_{\tau\in S_l}\gamma_\tau\otimes(\tau\cdot T(\xi_l))$; the $S_l$-invariance of $\gamma$ gives $\gamma_\tau=\tau\cdot\gamma_{\Id}$ for every $\tau$, and therefore
\[ \gamma=\frac{1}{l!}\sum_{\tau\in S_l}(\tau\cdot \beta)\otimes (\tau\cdot T(\xi_l))=R(\beta\otimes T(\xi_l))=RE_n(\beta),\qquad \beta=l!\,\gamma_{\Id}\in \Hom^*(V^{\otimes l},V).\]

In order to conclude the proof we only need to prove that $\varphi=[\mu,\beta]_{\Ge}$.
Since $\gamma=RE_n(\beta)$ and $N^\vee R=N^\vee$, we have $N^\vee(\gamma)=\Lambda_n(\beta)$. Applying $N^\vee$ 
to the equality $RE_n(\varphi)=R[E_n(\mu),\gamma]_{\Ge}$ obtained above we get
\[\Lambda_n(\varphi)=N^\vee[E_n(\mu),\gamma]_{\Ge}=[\Lambda_n(\mu),\Lambda_n(\beta)]_{\NR}=\Lambda_n([\mu,\beta]_{\Ge}).\]

On the other hand $\Lambda_n$ is injective by Corollary~\ref{cor.amitsur}; 
since $\varphi-[\mu,\beta]_{\Ge}\in \Hom^*(V^{\otimes p},V)$, this gives $\varphi=[\mu,\beta]_{\Ge}$.
\end{proof}

\bigskip
\section{Formality descent}
\label{sec.descent}

Recall that an   $A_{\infty}[1]$-algebra is called \emph{formal} if it is quasi-isomorphic  to an $A_{\infty}[1]$-algebra 
$(V,\mu)$ with $\mu_i=0$ for every $i\not=2$.

\begin{definition}
An  $A_{\infty}[1]$-algebra  is  called
\emph{gauge $m$-formal} if  it is quasi-isomorphic  to a minimal  $A_{\infty}[1]$-algebra 
$(V,\mu)$ with $\mu_i=0$ for every $3\le i\le m+2$.  
\end{definition}

The name \emph{gauge $m$-formality} is due to C. Emprin \cite{Emp26}: the same notion was previously called $m$-formality in  \cite{DCH,kaledin,lunts}, and the change in terminology is motivated by conflicts with a large part of the literature where $m$-formality has a completely different meaning. 
% da vedere prima o poi anche Melani-Rubio

It is not difficult to prove that an  $A_{\infty}[1]$-algebra is formal if and only if it is gauge $m$-formal for every $m$ (see e.g. \cite[Lem. 4.2]{kaledin} and \cite[Prop. 5.8]{lunts}). The key point in the proof is the existence of a cohomological obstruction for  
gauge $m$-formality of minimal algebras, described in the following lemma.

\begin{lemma}\label{lem.gaugevnngauge}
Let $m\ge 1$ be a fixed integer and let $(V,\mu)$ be a minimal $A_{\infty}[1]$-algebra 
with $\mu_i=0$ for every $2<i\le m+1$. Then $(V,\mu)$ is gauge $m$-formal if and only if there exists $\alpha\in \Hom^0(V^{\otimes(m+1)},V)$ such that $\mu_{m+2}=[\mu_2,\alpha]_{\Ge}$.
\end{lemma}

\begin{proof} This is  Corollary 5.7 (b) of \cite{lunts}; however, since Lunts works in the framework of deformations to the normal cone and Kaledin classes, the equivalence with our claim is not immediate, and we believe it useful to sketch here a direct proof.

One implication is easy: assume $m\ge 1$ and $\mu=\mu_2+[\mu_2,\alpha]_{\Ge}+\mu_{m+3}+\cdots$ for some 
$\alpha\in \Hom^0(V^{\otimes(m+1)},V)$ and consider the coalgebra automorphism 
$F=\exp(\widehat{\alpha})\colon T^c(V)\to T^c(V)$. Then  
$\pi F\widehat{\mu}F^{-1}$ has no components of arity $i$, for every  $i=3,\ldots,m+2$.
In fact,   denoting $f=\pi F$ and $\mu'=\pi F\widehat{\mu}F^{-1}$ we have 
\[ \mu'=\pi\exp([\widehat{\alpha},-])\widehat{\mu}=
\exp([\alpha,-]_{\Ge})\mu=\mu-[\mu,\alpha]_{\Ge}+\sum_{i\ge 2}\frac{[\alpha,-]_{\Ge}^i}{i!}\mu.\]
Since $[\alpha,-]_{\Ge}(\Ge_h(V))\subset \Ge_{h+m}(V)$ we have $\mu'_i=0$ for every $i=3,\ldots,m+2$ and therefore $f\colon (V,\mu)\rightsquigarrow(V,\mu')$ is an isomorphism.

Conversely, assume $(V,\mu)$ gauge $m$-formal; since every quasi-isomorphism of minimal $A_{\infty}[1]$-algebras is an isomorphism,  there exists an isomorphism of differential graded coalgebras $F\colon (T^c(V),\widehat{\mu})\to (T^c(V'),\widehat{\mu'})$ with 
$\mu'_i=0$ for $i=1$ and $3\le i\le m+2$. Composing possibly with the inverse of 
the isomorphism of graded coalgebras induced by the linear component of $\pi F$ it is not restrictive to assume $V'=V$ and $\pi F=\Id_V+f_2+f_3+\cdots$; in particular, $\mu'_2=\mu_2$.

Since $(F-\Id_{T^c(V)})(V^{\otimes q})\subset \bigoplus_{i=1}^{q-1}V^{\otimes i}$ for every $q$, it makes sense to take the logarithm of $F$ and write $F=\exp(\widehat{\alpha})$ for some $\alpha\in \Hom^0(T^c(V),V)$ with $\alpha_1=0$. The same computation as above implies that 
$\mu'=\exp([\alpha,-]_{\Ge})\mu$, or equivalently
\begin{equation}\label{equ.gaugepippo} 
\mu'-\mu=[\alpha,\mu]_{\Ge}+H([\alpha,-]_{\Ge})([\alpha,\mu]_{\Ge}),\quad\text{where}\quad H(x)=\frac{e^x-1-x}{x}=\frac{1}{2}x+\cdots.\end{equation}
Since $\alpha_1=0$ the operators $[\alpha,-]_{\Ge}$  and $H([\alpha,-]_{\Ge})$  strictly increase the arity; comparing the components of arity $3,\ldots,m+2$ in
\eqref{equ.gaugepippo} we get inductively $[\alpha_i,\mu_2]_{\Ge}=0$
for $i=2,\ldots,m+1$  and $\mu_{m+2}=[\mu_2,\alpha_{m+1}]_{\Ge}$.
\end{proof}

The notions of formality and gauge $m$-formality extend immediately, mutatis mutandis, to $L_{\infty}[1]$-algebras; as above formality is equivalent to gauge $m$-formality for every $m$. The following result is the analogue of Lemma~\ref{lem.gaugevnngauge}.

\begin{lemma}\label{lem.gaugevnnL}
Let $m\ge 1$ be a fixed integer and let $(V,q)$ be a minimal $L_{\infty}[1]$-algebra 
with $q_i=0$ for every $2<i\le m+1$. Then $(V,q)$ is gauge $m$-formal if and only if there exists $\alpha\in \Hom^0(V^{\odot(m+1)},V)$ such that $q_{m+2}=[q_2,\alpha]_{\NR}$.
\end{lemma}

\begin{proof} This is \cite[Lem.~6.2]{Ma15}; it is worth noticing that the recently discovered error in \cite[Lem.~5.3]{Ma15} does not affect the validity of this result, see \cite{cubo} and the erratum in the last arxiv version of \cite{Ma15}.

Alternatively, replace $V^{\otimes i}$ with $V^{\odot i}$ and $T^c(V)$ with 
$S^c(V)$ in the direct proof of Lemma~\ref{lem.gaugevnngauge}.
\end{proof}

\begin{theorem}\label{thm.descentgaugeformality} 
Let $(V,\mu)$ be an $A_{\infty}[1]$-algebra such that the $L_{\infty}[1]$-algebra 
$(V\otimes M_n,\Lambda_n(\mu))$ is gauge $m$-formal for some $0\le m\le n-2$. Then also  
$(V,\mu)$ is gauge $m$-formal.
\end{theorem}

\begin{proof} If $m=0$ there is nothing to prove. If $m>0$ we can assume by induction that 
$(V,\mu)$ is gauge $(m-1)$-formal. Since by Proposition~\ref{prop.lieficationB} the functor $\Lambda_n$ preserves quasi-isomorphisms, by homotopy transfer \cite{Kad,HK} it is not restrictive to assume $\mu_1=0$ and $\mu_i=0$ for every 
$2<i\le m+1$. Since  the minimal $L_{\infty}[1]$-algebra $(V\otimes M_n,\Lambda_n(\mu))$ is gauge $m$-formal, by Lemma~\ref{lem.gaugevnnL} there exists 
$\alpha\in \Hom^0((V\otimes M_n)^{\odot(m+1)},V\otimes M_n)$ such that 
$\Lambda_n(\mu_{m+2})=[\Lambda_n(\mu_{2}),\alpha]_{\NR}$ and, since $m+2\le n$, by Theorem~\ref{thm.LQT} (with $q=2$ and $p=m+2$), there exists $\beta\in \Hom^0(V^{\otimes(m+1)},V)$ such that $\mu_{m+2}=[\mu_2,\beta]_{\Ge}$. Then the gauge $m$-formality of $(V,\mu)$ follows from 
Lemma~\ref{lem.gaugevnngauge}.
\end{proof}

The bound  $m\le n-2$ in Theorem~\ref{thm.descentgaugeformality} is due to a  technical limitation of our method of proof but we do not know whether it is optimal. Moreover,   Theorem~\ref{thm.descentgaugeformality} is  empty for $n=2$ (every DG-algebra is gauge $0$-formal), whereas the formality of $\gl_2(A)$ gives nontrivial information about the homotopy type of $A$, cf. Example~\ref{ex.iwasawa} below.
The examples known to us leave open the possibility of a better range.

\begin{question} Does Theorem~\ref{thm.descentgaugeformality} hold in the range $m\le 2n-3$?
\end{question}

\begin{remark} It is possible to see that Theorem~\ref{thm.LQT} is generally false for $p>n$; however, it is applied in the proof of Theorem~\ref{thm.descentgaugeformality} under the special conditions  $q=2$ and $[\mu,\varphi]_{\Ge}=0$.
\end{remark}

The following example shows that  Theorem~\ref{thm.descentgaugeformality} fails for  $m=2n-2\ge 2$.

\begin{example}\label{ex.nonformal}
For a fixed integer $n\ge 2$ consider  the
graded vector space $V=V^0\oplus V^1$ with $\dim V^0=2n$ and $\dim V^1=1$, and
choose $\mu\colon(V^0)^{\otimes 2n}\to V^1$
as a nontrivial alternating form, extended by $0$ on all the other direct summands of $T^c(V)$.  Since $\Hom^2(T^c(V),V)=0$ we have $[\mu,\mu]_{\Ge}=0$ and then 
$(V,\mu)$ is an $A_{\infty}[1]$-algebra that is gauge
$(2n-3)$-formal but not gauge $(2n-2)$-formal.

Let $e$ be a basis of $V^1$ and let $v_1,\ldots,v_{2n}\in V^0$ be a basis such that  $\mu(v_1,\ldots,v_{2n})=e$.
Then for every $1\le i_1\le i_2\le\cdots\le i_{2n}\le 2n$
and every sequence
$A_1,\ldots,A_{2n}\in M_n$ we have
\[ \Lambda_{n}(\mu)(v_{i_1}\otimes A_1,\ldots,v_{i_{2n}}\otimes A_{2n})=
\sum_{\sigma\in S_{2n}}\mu(v_{i_{\sigma(1)}},\ldots,v_{i_{\sigma(2n)}})\otimes
A_{\sigma(1)}\cdots A_{\sigma(2n)}.\]
Notice that no Koszul signs appear, since all the vectors $v_{i_h}\otimes A_h$ have degree $0$.
If $i_h\not=h$ for some $h$, then there exists $h\not=k$ such that
$i_h=i_k$, and the above quantity vanishes by antisymmetry of $\mu$. If
$i_h=h$ for every $h$ then the above quantity becomes
\[ \sum_{\sigma\in S_{2n}}\mu(v_{\sigma(1)},\ldots,v_{\sigma(2n)})\otimes
A_{\sigma(1)}\cdots A_{\sigma(2n)}=e\otimes\sum_{\sigma\in S_{2n}}\sgn(\sigma)A_{\sigma(1)}\cdots A_{\sigma(2n)}=0,\]
where the second equality follows by  Amitsur--Levitzki identity \cite{AL50,Ros76}.

Since the tensors $(v_{i_1}\otimes A_1)\odot \cdots\odot(v_{i_{2n}}\otimes A_{2n})$ generate
$(V^0\otimes M_n)^{\odot 2n}$ we have $\Lambda_n(\mu)=0$ and then the 
$L_{\infty}[1]$-algebra 
$(V\otimes M_n,\Lambda_n(\mu))$ is formal.
\end{example}

\begin{corollary}\label{cor.descentformality} An $A_{\infty}[1]$-algebra $(V,\mu)$ is formal if and only if the $L_{\infty}[1]$-algebra $(V\otimes M_n,\Lambda_n(\mu))$ is formal for infinitely many values of $n$.
\end{corollary}

\begin{proof} Immediate consequence of Theorem~\ref{thm.descentgaugeformality} and 
the fact that an $A_{\infty}[1]$-algebra is formal if and only if it is gauge $m$-formal for every $m$.
\end{proof}

\bigskip
\section{D\'ecalage of DG-algebras and proof of Theorem~\ref{thm.main2}}

We follow \cite[Sec. 10.6]{LMDT} for the choice of signs in d\'ecalage functors. 

By definition, the d\'ecalage of a DG-algebra $(A,d,\cdot)$  is the $A_{\infty}[1]$-algebra $(V,\mu_1,\mu_2,\ldots)$, where $V=A[1]$ and,
if $s\colon V\to A$ denotes the tautological isomorphism of degree $+1$, then
\begin{equation}\label{eq.decalage}
s\mu_1(v)=-d(sv),\qquad s\mu_2(u,v)=-(-1)^{\bv{u}}\,(su)\cdot (sv),\qquad \mu_k=0\ \text{ for } k\ge3.
\end{equation}

One checks immediately that $(V,\mu_1,\mu_2,0,\ldots)$ as above is an 
$A_{\infty}[1]$-algebra: the condition $[\mu_1,\mu_1]_{\Ge}=0$ corresponds to $d^2=0$, the condition 
$[\mu_1,\mu_2]_{\Ge}=0$ corresponds to the Leibniz rule 
$d(a\cdot b)=d(a)\cdot b+(-1)^{\bar{a}}a\cdot d(b)$ and  $[\mu_2,\mu_2]_{\Ge}=0$ corresponds to the associativity of the product.

By bar-cobar construction, see e.g. \cite[Lem. 1.3.2.3]{LH03}, two DG-algebras are quasi-isomorphic if and only if their d\'ecalages are quasi-isomorphic $A_{\infty}[1]$-algebras.
In particular, a DG-algebra $A$ is formal if and only if its d\'ecalage is formal.
\medskip

Similarly, the d\'ecalage of a DG-Lie  algebra
$(L,d,[-,-])$ is the $L_{\infty}[1]$-algebra $(U,q_1,q_2,\ldots)$, where $U=L[1]$ and,
if $s\colon U\to L$ denotes the tautological isomorphism of degree $+1$, then
\begin{equation}\label{eq.decalageLie}
s q_1(x)=-d(sx),\qquad sq_2(x,y)=-(-1)^{\bar{x}}\,[sx,sy],\qquad q_k=0\ \text{ for } k\ge3.
\end{equation}
Here the conditions $[q_1,q_1]_{\NR}=0$, $[q_1,q_2]_{\NR}=0$ and $[q_2,q_2]_{\NR}=0$ correspond, respectively, to $d^2=0$, Leibniz rule and Jacobi identity.

Also in this case, two DG-Lie algebras are quasi-isomorphic if and only if their d\'ecalages
are quasi-isomorphic, see e.g. \cite[Thm. 12.6.5]{LMDT}, and a DG-Lie algebra is formal if and only if its d\'ecalage is formal.

In view of the above considerations it makes sense to define gauge $m$-formality also for DG-algebras and DG-Lie algebras. More precisely, 
a DG-algebra (resp.: a DG-Lie algebra) is gauge $m$-formal if its d\'ecalage is gauge $m$-formal.

\begin{lemma}\label{lem.decalage}
Let $A$ be a DG-algebra and $(V,\mu_1,\mu_2)$, $V=A[1]$, its d\'ecalage \eqref{eq.decalage}. Then via the natural identification 
$(A\otimes M_n)[1]=A[1]\otimes M_n$, the $L_{\infty}[1]$-algebra 
$(V\otimes M_{n},q_1=\Lambda_n(\mu_1),q_2=\Lambda_n(\mu_2))$ is the d\'ecalage \eqref{eq.decalageLie} of the DG-Lie algebra
$\gl_n(A)$, i.e.
\[sq_1(x)=-d(sx),\qquad sq_2(x,y)=-(-1)^{\bv x}[sx,sy],\qquad x,y\in V\otimes M_n.\]
\end{lemma}

\begin{proof} The identification $(A\otimes M_n)[1]=A[1]\otimes M_n$ means that the tautological isomorphism $s\colon (A\otimes M_n)[1]\to (A\otimes M_n)$ is 
equal to $s\otimes \Id_{M_n}$. 
For $x=u\otimes X$ and $y=v\otimes Y$ we get
$sq_1(x)=-d(sx)$ and, 
\[\begin{split}
sq_2(x,y)&=s(\mu_2(u,v)\otimes XY+(-1)^{\bv{u}\,\bv{v}}\mu_2(v,u)\otimes YX)\\
&=-(-1)^{\bv{u}}(su)(sv)\otimes XY-(-1)^{\bv{u}\,\bv{v}+\bv{v}}(sv)(su)\otimes YX\\
&=-(-1)^{\bv{u}}\left((su)(sv)\otimes XY-(-1)^{(\bv{u}+1)(\bv{v}+1)}(sv)(su)\otimes YX\right)=-(-1)^{\bv{x}}[sx,sy].
\end{split}\]
\end{proof}

As an immediate consequence of Theorem~\ref{thm.descentgaugeformality} and Lemma~\ref{lem.decalage} we have the following result.

\begin{theorem}\label{thm.mainth} Let $A$ be a DG-algebra such that the DG-Lie algebra 
$\gl_n(A)$ is gauge $m$-formal for some $0\le m\le n-2$. Then $A$ is gauge $m$-formal.
\end{theorem}

\begin{corollary}\label{cor.mainth}
For a DG-algebra $A$ the following are equivalent: 
\begin{enumerate}
\item $A$ is associatively formal;
\item $M_n(A)$ is associatively formal for every $n$;
\item $\gl_n(A)$ is DG-Lie formal  for every
$n$; 
\item $\gl_n(A)$ is DG-Lie formal for infinitely many $n$.
\end{enumerate}
\end{corollary}

\begin{proof} Since the differential acts entrywise, every morphism of DG-algebras $f\colon A\to B$, with induced morphism in cohomology $H^*(f)\colon H^*(A)\to H^*(B)$,  induces a morphism of DG-algebras 
$M_n(f)\colon M_n(A)\to M_n(B)$ with $H^*(M_n(f))=M_n(H^*(f))$; hence $M_n(-)$, and a fortiori
$\gl_n(-)$, preserves quasi-isomorphisms. Since moreover $H^*(M_n(A))=M_n(H^*(A))$, if $A$ is associatively formal
then $M_n(A)$ is associatively formal and the DG-Lie algebra $\gl_n(A)$ is formal for every $n$. This proves the implications $(1)\Rightarrow (2)\Rightarrow (3)\Rightarrow (4)$.

Conversely, assume that $\gl_n(A)$ is DG-Lie formal  for infinitely many $n$, then for every $m\ge 0$ there exists $n\ge m+2$ such that $\gl_n(A)$ is DG-Lie formal. Hence $\gl_n(A)$ is also gauge $m$-formal as DG-Lie algebra and by Theorem~\ref{thm.mainth}
the algebra $A$ is gauge $m$-formal. Since $A$ is associatively formal if and only if it is gauge $m$-formal for every $m$ the proof is concluded.
\end{proof}

\bigskip
\section{Examples and applications}% fatta!

\subsection{The algebra of infinite matrices}

The implication $(4)\Rightarrow (3)$ in Corollary~\ref{cor.mainth} follows more easily from the following formality transfer result.

\begin{theorem}[{\cite[Thm. 1.1]{cubo}, see also \cite{Emp26}}]\label{thm.cubo} 
Let $M$ be a formal DG-Lie algebra and $L\subseteq M$ a DG-Lie subalgebra. If 
$M=L\oplus K$ with $K$ a differential graded $L$-submodule of $M$, then also $L$ is DG-Lie formal.
\end{theorem}

The above theorem implies in particular that, for every DG-algebra $A$, if $\gl_n(A)$ is DG-Lie formal, then $\gl_m(A)$ is DG-Lie formal for every $m\le n$. 
In fact, for every $m<n$ 
we can embed $\gl_m(A)$ into $\gl_n(A)$ as the
upper-left block, i.e.
\[ \gl_{m}(A)=\{(a_{ij})\in \gl_{n}(A)\mid a_{ij}=0 \text{ if }i>m\text{ or }j>m\}.\]
Defining
\[ K=\{(a_{ij})\in \gl_{n}(A)\mid a_{ij}=0 \text{ if }i\le m\text{ and }j\le m\},\]
we have that $K$ is a differential graded $\gl_{m}(A)$-submodule of $\gl_{n}(A)$ such that 
$\gl_{n}(A)=\gl_{m}(A)\oplus K$. Apply Theorem~\ref{thm.cubo}.

\begin{remark}\label{rem.AL}
The Amitsur--Levitzki identity also shows the necessity of infinitely many values of $n$ in the implication $(4)\Rightarrow (1)$ of Corollary~\ref{cor.mainth}. 
In fact, given $n\ge 2$, by bar-cobar rectification there exists a DG-algebra $A$ such that its d\'ecalage is quasi-isomorphic to the $A_{\infty}[1]$-algebra $(V,\mu)$ of Example~\ref{ex.nonformal}. Then $A$ is not associatively formal, while 
$\gl_m(A)$ is DG-Lie formal for every $m\le n$.

The same argument shows that there does not exist any finite-dimensional associative algebra $B$ such that the DG-Lie formality of $A\otimes B$ implies the associative formality of $A$, for every DG-algebra $A$. To this end it is sufficient to embed $B$ into $M_n$ for some $n\ge 2$ (we can take $n=1+\dim_{\K}B$, since $B$ acts faithfully by multiplication on its unitalization $\K\oplus B$) and observe that the Amitsur--Levitzki identity also gives 
$\Lambda_B(\mu)=0$.

\end{remark}

By definition, the algebra $\gl(A)$ is the colimit, over the directed set $\mathbb{N}$, of the upper-left inclusions
$\gl_m(A)\subseteq\gl_n(A)$, see e.g. \cite[10.2.1]{Lo98}; we can see $\gl(A)$ as the algebra of infinite matrices $(a_{ij})$ with $1\le i,j<\infty$, $a_{ij}\in A$ and $a_{ij}=0$ for all but finitely many pairs  $(i,j)$. As above, for every  integer  $n>0$ we can write 
$\gl(A)=\gl_n(A)\oplus K_n$ where 
\[ K_n=\{(a_{ij})\in \gl(A)\mid a_{ij}=0 \text{ if }i\le n\text{ and }j\le n\}.\]
According to Theorem~\ref{thm.cubo}, if $\gl(A)$ is DG-Lie formal, then  
$\gl_n(A)$ is DG-Lie formal. 

Since the underlying DG-vector space of $\gl(A)$ is the direct limit of the underlying 
DG-vector spaces of $\gl_n(A)$, the cohomology $H^*(\gl(A))$ is the colimit of 
$H^*(\gl_n(A))$, and  Corollary~\ref{cor.mainth}  immediately gives the following result. 

\begin{corollary}\label{cor.infinitematrices} Let $A$ be a DG-algebra. 
Then $A$ is associatively formal if and only if 
$\gl(A)$ is DG-Lie formal.
\end{corollary}

\subsection{The case of graded commutative algebras}

Theorem~\ref{thm.main2} remains true if we consider commutative formality instead of associative formality. In fact, by a theorem of Saleh \cite[Thm. 1.3]{Sa}, a differential graded commutative algebra is commutatively formal   if and only if it is associatively formal. More generally, by \cite[Thm. A]{CPRW} two commutative DG-algebras are 
associatively quasi-isomorphic  if and only if they are commutatively quasi-isomorphic. 
This implies  immediately the following corollary.

\begin{corollary}\label{cor.maincomm}
A commutative DG-algebra $A$ is commutatively formal  if and only if  
$\gl_n(A)$ is DG-Lie formal   for infinitely many values of  $n$.
\end{corollary}

\begin{remark}
For every commutative DG-algebra $A$ it makes sense to consider the DG-Lie algebras 
$\sl_n(A)\subseteq \gl_n(A)$ of traceless matrices. Then $\sl_n(A)$ is DG-Lie formal if and only if $\gl_n(A)$ is DG-Lie formal; in fact $\gl_n(A)=\gl_1(A)\times 
\sl_n(A)$ and, since $\gl_1(A)$ is abelian, the formality of $\sl_n(A)$ implies the formality of  $\gl_n(A)$. Conversely, if $\gl_n(A)$ is formal, then $\sl_n(A)$ is formal by Theorem~\ref{thm.cubo} (in this case, since $\gl_1(A)$ is a Lie ideal, there exists a much simpler direct proof). 
\end{remark}

\begin{example}\label{ex.iwasawa} 
One of the best known examples of nonformal commutative DG-algebras is the Chevalley--Eilenberg algebra of the nilpotent Lie algebra $\mathfrak{h}_1$ of  strictly upper triangular $3\times 3$ matrices. More concretely, let $x,y,z$ be a basis of a vector space 
$V$ and define the commutative DG-algebra $A$ as the exterior algebra of $V$, equipped with the unique differential $d$ such that $dx=dy=0$, $dz=-x\wedge y$. For $\K=\mathbb{R}$ we can see $A$ as the algebra of invariant differential forms on the Lie group of triangular unipotent $3\times 3$ matrices.

Then, as proved by Douady \cite{Douady}, see also \cite{indam} and \cite[Sec. 6.7]{LMDT}, the DG-Lie algebra $\sl_2(A)$ is not formal.
\end{example}

\begin{example}\label{ex.nonformalcomm} 
For every $n\ge 2$, a  polynomial identity of degree $n^2+1$ in 
$M_n$ is given by the noncommutative multilinear polynomial
\[ \begin{split}\psi(x_1,\ldots,x_{n^2+1})&=\sum_{\sigma\in S_{n^2}}
\sgn(\sigma)[x_{\sigma(1)},[x_{\sigma(2)},[\cdots [x_{\sigma(n^2)},x_{n^2+1}]\cdot]]]\\
&=\sum_{\tau\in S_{n^2+1}}c_{\tau}x_{\tau(1)}x_{\tau(2)}\cdots x_{\tau(n^2+1)}
,\qquad c_{\tau}\in \Z.\end{split}\]
The polynomial $\psi$ is nontrivial, since the monomial $x_1x_2\cdots x_{n^2+1}$ appears only for $\sigma=\Id$, and then $c_{\Id}=1$. 
In order to see that $\psi$ vanishes for every sequence of $n^2+1$ matrices $X_1,\ldots,X_{n^2+1}\in M_n$ it is not restrictive to assume $X_i\in \sl_n$ for every 
$i$. Then, for every fixed $X_{n^2+1}$, the function 
\[ (X_1,\ldots,X_{n^2})\mapsto \psi(X_1,\ldots,X_{n^2+1})\]
is multilinear skew-symmetric on a vector space of dimension $n^2-1$. 

Consider  the
graded vector space $V=V^0\oplus V^1$ with $\dim V^0=n^2+1$ and $\dim V^1=1$, and
choose bases $v_1,\ldots,v_{n^2+1}\in V^0$, $e\in V^1$. 
Define the $A_{\infty}[1]$-algebra $(V,\mu)$ by setting $\mu_i=0$ for $i\not=n^2+1$, and 
$\mu_{n^2+1}\colon V^{\otimes(n^2+1)}\to V$ as 
$\mu_{n^2+1}(v_{\tau(1)},\ldots,v_{\tau(n^2+1)})=c_{\tau}e$, extended by $0$ in all other  basis inputs. As in Example~\ref{ex.nonformal} the $A_{\infty}[1]$-algebra $(V,\mu)$ is not gauge $(n^2-1)$-formal and  $\Lambda_n(\mu)=0$; in fact, since 
$\Lambda_n(\mu)$ is defined in the reduced symmetric coalgebra it is enough to observe that 
\[  \Lambda_n(\mu_{n^2+1})(v_1\otimes X_1,\ldots,v_{n^2+1}\otimes X_{n^2+1})=e\otimes \psi(X_1,\ldots,X_{n^2+1})=0\]
for every $X_1,\ldots,X_{n^2+1}\in M_n$.
\end{example}

Example~\ref{ex.nonformalcomm} implies that 
also in the commutative case it is necessary to consider infinitely many values of $n$ in Corollary~\ref{cor.maincomm}. If we regards  the variables $X_1,\ldots,X_{n^2+1}$ as the dual basis of $v_1,\ldots,v_{n^2+1}$, then 
$\psi(X_1,\ldots,X_{n^2+1})$ is a homogeneous Lie element in the tensor algebra $T((V^0)^\vee)$ and then, by Ree's theorem \cite[Thm. 2.2]{Ree58}, cf. \cite[Thm. 1.3.6]{LV}, the morphism  
$\mu=e\otimes \psi\colon T^c(V^0)\to V^1$, extended by $0$ on all the other direct summands of $T^c(V)$,  annihilates the image of all nontrivial shuffle maps
$\mathrm{sh}\colon V^{\otimes i}\otimes V^{\otimes j}\to V^{\otimes(i+j)}$, $i,j\ge 1$ \cite[Sec. 1.3.2]{LV}.
This means that $(V,\mu)$ is the d\'ecalage of a $C_{\infty}$-algebra and then, by bar-cobar reconstruction,  it is quasi-isomorphic, as $A_{\infty}[1]$-algebra, to the d\'ecalage of a commutative DG-algebra. Hence, for every $n\ge 2$ there exists a commutative DG-algebra
$A$ which is not  formal and such that $\gl_m(A)$ is DG-Lie formal for every $m\le n$;

\begin{remark}
For $n\ge 2$ the $A_\infty[1]$-algebra $(V,\mu)$ of Example~\ref{ex.nonformal} is not
quasi-isomorphic to the d\'ecalage of any commutative DG-algebra.
In fact, since $\mu_2=\cdots=\mu_{2n-1}=0$, every minimal $A_\infty[1]$-algebra
isomorphic to $(V,\mu)$ is of the form $(V',\mu')$ with 
$\mu'_2=\cdots=\mu'_{2n-1}=0$ and
$\mu'_{2n}$ obtained from $\mu_{2n}$ by a linear change of coordinates in $V$; in particular, 
$\mu'_{2n}$ vanishes on shuffles if and only if $\mu_{2n}$ does. On the other hand, for
$v_1,\ldots,v_{2n}\in V^0$,
\[ \mu_{2n}\bigl(\mathrm{sh}(v_1\otimes v_2;\,v_3\otimes\cdots\otimes v_{2n})\bigr)
=\Bigl(\sum_{\sigma\in\mathrm{Sh}(2,2n-2)}\sgn(\sigma)\Bigr)e=n\,e\neq 0,\]
hence no such structure is $C_\infty$, whereas every graded commutative
DG-algebra admits a minimal $C_\infty$ model by homotopy transfer.
\end{remark}

\medskip
\subsection{Cyclic DG-algebras of degree 2}

As another application of our results we can prove the following  associative formality criterion  for cyclic DG-algebras of degree 2 as a consequence of the DG-Lie formality criterion  proved in \cite{BMM2}.

\begin{theorem}\label{thm.cyclicformality} 
Let $A$ be a DG-algebra over a field $\K$ of characteristic 0, with finite dimensional cohomology. Assume that:
\begin{enumerate}

\item $H^i(A)=0$ for every $i\not=0,1,2$.

\item There exists a closed graded symmetric form $\varphi\in \Hom^{-2}(A^{\odot 2},\K)$ such that $\varphi(xy,z)=\varphi(x,yz)$ for every $x,y,z\in A$, and the induced map
$\varphi\colon H^i(A)\times H^{2-i}(A)\to \K$ is a perfect pairing for $i=0,1,2$.

\item There exists a morphism of  associative algebras $h\colon B\to Z^0(A)$ 
such that the induced map $h(B)\to H^0(A)$ is bijective and $A$ is homotopy equivalent to 
$H^*(A)$ as a differential graded $B$-bimodule.
\end{enumerate}
Then $A$ is associatively formal.
\end{theorem}

\begin{proof} The homotopy equivalence of point (3)  
is equivalent to the existence of a direct sum decomposition of differential graded $B$-bimodules
$A=H^*\oplus K^*\oplus d(K^*)$, where $d$ is the differential of $A$ and $d(H^*)=0$; possibly replacing
$H^0$ with $h(B)$ we can assume that $H^*$ and $K^*$ are closed under multiplication with elements of $H^0$. In particular,  the Lie-ification of $A$ satisfies the assumption of \cite[Thm. 1.2]{BMM2}, and therefore $A$ is DG-Lie formal.

By Theorem~\ref{thm.main2} it is sufficient to prove that 
$M_n(A)$ satisfies the conditions 
(1), (2) and (3)  for every $n>0$. This is almost immediate: we may consider the morphism of associative algebras $h_n=M_n(h)\colon M_n(B)\to Z^0(M_n(A))=M_n(Z^0(A))$ and 
\[\varphi_n\colon M_n(A)^{\odot 2}\to \K,\qquad \varphi_n((x_{ij}),(y_{ij}))=\sum_{i,j=1}^n
\varphi(x_{ij},y_{ji}).\]
\end{proof}   

\begin{remark} It is also possible to prove Theorem~\ref{thm.cyclicformality} directly, by translating in the context of $A_{\infty}$-algebras the same argument for $L_{\infty}$-algebras used in the proof of \cite[Thm. 1.2]{BMM2}; this direct approach has some  points in common with the proof of the formality theorem of 2CY-algebras given in \cite{davison}.
\end{remark}

\medskip
\subsection{Derived endomorphisms of coherent sheaves}
\label{subsec.coherent}

A DG-Lie algebra $L$ is called quadratic if the vector space $H^1(L)$ is 
finite dimensional and the  base space of the hull of $\Def_L$ is 
isomorphic to the formal germ at the origin of the quadratic cone 
$\{x\in H^1(L)\mid [x,x]=0\}$.

By standard and well known results \cite{GM,LMDT}, every formal DG-Lie  algebra with finite dimensional $H^1$ is quadratic, but the converse is generally false.

For a coherent sheaf $\sF$ on a projective scheme over a field of characteristic 0, the DG-Lie algebra controlling deformations of $\sF$ is given by the Lie-ification of the 
DG-algebra of derived endomorphisms $\REnd(\sF)$; this DG-algebra, which is defined up to associative quasi-isomorphisms,  can be represented for instance by the DG-algebra of  endomorphisms of an injective resolution $\sF\to \sI^*$. In particular, 
$\REnd(\sF^{\oplus n})=M_n(\REnd(\sF))$ and Corollary~\ref{cor.main2} follows immediately from Theorem~\ref{thm.main2}.

Assume that $\sF$ is a polystable sheaf on a smooth complex projective surface. Then, according to \cite[Thm. 1.1]{BMM1}, the DG-Lie algebra $\REnd(\sF)$ is quadratic if and only if it is DG-Lie formal. Since polystability is preserved by tensor products with trivial vector bundles,  an immediate application of Corollary~\ref{cor.main2} gives the following theorem.

\begin{theorem} Let $\sF$ be a polystable sheaf on a smooth complex projective surface. 
Then 
the DG-algebra $\REnd(\sF)$ is associatively formal if and only if the 
DG-Lie 
algebra $\REnd(\sF^{\oplus n})$ is quadratic for infinitely many values of $n$.
\end{theorem}

\begin{theorem}\label{thm.Kod0}
Let $\sF$ be a polystable coherent sheaf on a smooth minimal projective surface
of Kodaira dimension $0$. Then the DG-algebra $\REnd(\sF)$ is associatively
formal.
\end{theorem}

\begin{proof} For every $n$ the sheaf $\sF^{\oplus n}$ is polystable, hence
$\gl_n(\REnd(\sF))\simeq\REnd(\sF^{\oplus n})$ is DG-Lie formal by
\cite[Thm.~1.1]{BMM2}. Apply Corollary~\ref{cor.main2}.
\end{proof}

For K3 surfaces this is the Kaledin--Lehn conjecture \cite{KL07} in its
original associative form, first proved by Budur and Zhang \cite{BZ19}; for K3
and abelian surfaces it also follows from the results of \cite{davison} on
2-Calabi--Yau categories.

\end{document}